\documentclass[11pt]{article}

\usepackage[margin=1in]{geometry}
\usepackage{amsmath,amssymb,amsthm}
\usepackage{mathtools}
\usepackage[numbers,sort&compress]{natbib}
\usepackage[hidelinks]{hyperref}
\usepackage{xcolor}
\usepackage{cleveref}

\newtheorem{theorem}{Theorem}

\newtheorem{lemma}[theorem]{Lemma}
\newtheorem{claim}{Claim}

\title{Avoidable digraphs}
\author{Micha Christoph \and Raphael Steiner}
\date{}

\begin{document}
\maketitle

\begin{abstract}
For a (di)graph parameter $\rho$, call a fixed (di)graph $F$
\emph{$\rho$-avoidable} if there exists a function
$g_F:\mathbb{N}\rightarrow\mathbb{N}$ such that every (di)graph $G$ with
$\rho(G)\ge g_F(k)$ contains an $F$-free sub(di)graph $G'$ with
$\rho(G')\ge k$. Characterizing avoidable graphs encodes several important
local--global problems in graph theory. For example, the case when $\rho$
is the chromatic number corresponds to the only recently resolved 1969 problem of Erd\H{o}s and
Hajnal on subgraphs of large girth that
retain large chromatic number, and the case when $\rho$ is the minimum
degree corresponds to the still open conjecture of
Thomassen~\cite{Thomassen1983} from 1983 on subgraphs of large girth that
retain high minimum degree.

Addressing a problem raised in previous joint work with Janzer and
Petrova~\cite{ChristophEtAl2025}, we present a full solution to the case
when $\rho$ is the minimum outdegree: We show that a digraph is $\delta^+$-avoidable
if and only if it is not contained in the blow-up of a directed path.
\end{abstract}

\section{Introduction}

Many subareas of combinatorics, such as Ramsey theory, graph coloring and
structural graph theory, are concerned with the interplay of local and
global structure in discrete objects, which can often be cast under
meta-questions such as the following.

\begin{itemize}
    \item Which global assumptions about a discrete object enforce a
    certain local substructure? A good example is the famous
    Gy\'arf\'as--Sumner conjecture~\cite{Gyarfas1975,Sumner1981},
    claiming that high chromatic number forces the existence of a large
    complete graph or of any given tree as an induced subgraph.

    \item Which local restrictions lead to global structure? A good
    example is the Erd\H{o}s--Hajnal
    conjecture~\cite{ErdosHajnal1977,ErdosHajnal1989}, claiming that the
    exclusion of any fixed induced subgraph from an $n$-vertex graph
    enforces the existence of huge (polynomial in $n$) homogeneous sets.

    \item How much can the local structure be restricted while retaining
    a global property? A great example of this is the famous result of
    Erd\H{o}s~\cite{Erdos1959} that there exist graphs that are locally
    tree-like (have arbitrarily large girth) while being globally complex
    (have high chromatic number). Another good example is the long line of research on locally restricted Ramsey graphs, see e.g.~\cite{Folkman1970,NesetrilRodl1976,ReiherRodl2023}.
    \end{itemize}

In this work, we shall be inspired by three questions in graph theory
that can all be cast under the third point above. To do so, let $\rho$
be any (directed) graph parameter assigning a non-negative integer to
any given (di)graph. If $G$ is a (di)graph where $\rho(G)$ is huge, can
we then always find a \emph{locally restricted} subgraph $G'$ of $G$ for
which $\rho(G')$ is still large? And how far can we push these local
restrictions?

To make this question more precise, we say that a fixed (di)graph $F$
is \emph{$\rho$-avoidable} if there exists a function
$g_F:\mathbb{N}\rightarrow\mathbb{N}$ such that for every
$k\in\mathbb{N}$ and every (di)graph $G$ with $\rho(G)\ge g_F(k)$,
there exists a subgraph $G'$ of $G$ which is $F$-free (i.e., contains
no subgraph isomorphic to $F$) and satisfies $\rho(G')\ge k$. For a
given natural (di)graph parameter $\rho$, which (di)graphs are
$\rho$-avoidable? We believe that the study of this general question is
meaningful (and challenging) for many well-studied graph parameters.
Here is a brief summary of previous problems and results that fall under
this umbrella.

\begin{itemize}
    \item In 1969, Erd\H{o}s and Hajnal posed a
    problem~\cite[pp.~32--33]{Erdos1969} which, in its finite
    formulation~\cite[p.~284]{ErdosHajnal1985}, asks whether every graph
    of huge chromatic number has a subgraph of large chromatic number and
    girth. This is formally equivalent to the statement that a graph is
    $\chi$-avoidable if and only if it is not a forest. For many decades,
    very little progress was made on this fundamental question beyond
    R\"odl's proof~\cite{Rodl1977} that $C_3$ is $\chi$-avoidable.
    In 2026, Kohlmeyer and Kruer~\cite{KohlmeyerKruer2026}, building on
    an earlier construction due to Janzer, the second author and
    Sudakov~\cite{JanzerSteinerSudakov2026}, demonstrated that $C_4$ is
    not $\chi$-avoidable, thus negatively resolving the problem of
    Erd\H{o}s and Hajnal. This still left the problem of characterizing
    all $\chi$-avoidable graphs. The second
    author~\cite[Theorem~1.3]{Steiner2026} showed that every odd cycle
    (and thus every non-bipartite graph) is $\chi$-avoidable.
    Conversely, Nguyen and
    Walczak~\cite{NguyenWalczak2026} proved that no
    bipartite graph is $\chi$-avoidable. Thus, as recorded
    in that same paper, a graph is $\chi$-avoidable
    if and only if it is non-bipartite.

    \item In 1983, Thomassen~\cite{Thomassen1983} famously conjectured
    that every graph of huge minimum degree has a subgraph of large
    minimum degree and girth. This is formally equivalent to the
    statement that a graph is $\delta$-avoidable if and only if it is not
    a forest, and remains open. Since it is easily seen that non-bipartite
    graphs are $\delta$-avoidable (consider a maximum cut), the open
    question here is whether all even cycles are $\delta$-avoidable.
    This remains open for every even cycle except $C_4$, which was shown
    to be $\delta$-avoidable by K\"uhn and Osthus~\cite{KuhnOsthus2004}.

    \item In recent work, Janzer, Petrova and the
    authors~\cite{ChristophEtAl2025} initiated the systematic study of
    the directed analogue of Thomassen's question and asked which
    digraphs are $\delta^+$-avoidable, where $\delta^+$ denotes the
    minimum \emph{outdegree} of a digraph. The case of consistently
    directed cycles had already been settled by Dellamonica, Koubek,
    Martin and R\"odl~\cite{DellamonicaEtAl2011}, who proved that every
    directed cycle is $\delta^+$-avoidable. Janzer, Petrova and the
    authors~\cite{ChristophEtAl2025}
    proved that all orientations of $C_3$ and $C_5$ are $\delta^+$-avoidable
    and conjectured more generally that all orientations of odd cycles
    (and thus all non-bipartite digraphs) are $\delta^+$-avoidable.
    They also proved that no oriented tree and no complete bipartite
    graph with all edges directed from one side of the bipartition to
    the other is $\delta^+$-avoidable. More recently, Lei, Wang, Xu and
    Yang~\cite[Theorems~1.1 and~1.2]{LeiEtAl2026} characterized all
    orientations of $C_4$ which are $\delta^+$-avoidable and proved that
    every digraph admitting a \emph{height function} is not
    $\delta^+$-avoidable, thus answering two further problems posed
    in~\cite[Questions~6.2 and~6.3]{ChristophEtAl2025}. Here, given a
    digraph $D$, a \emph{height function} for $D$ is a mapping
    $h:V(D)\rightarrow\mathbb{Z}$ such that $h(v)=h(u)+1$ for every
    directed edge $u\to v$. It is easily seen that a digraph admits a
    height function if and only if it is a subgraph of a blow-up of
    some directed path. Such digraphs are sometimes called \emph{graded
    digraphs} in the literature~\cite{FoxHeWigderson2024,MorawskiWigderson2024}.
\end{itemize}

As the main result of this paper, we prove the converse of the
aforementioned result of Lei et al.~\cite[Theorem~1.1]{LeiEtAl2026}.
We show that every digraph which does not admit a height function
\emph{is} $\delta^+$-avoidable, hence fully characterizing this class
of digraphs.

\begin{theorem}\label{thm:pseudomain}
A digraph is $\delta^+$-avoidable if and only if it does not admit a
height function.
\end{theorem}

There are several other easy characterizations of digraphs with a height function, for example a digraph $D$ admits a height function if and only if for every cycle in $D$, the number of forward and backward arcs is equal. Furthermore, it is easy to see that they can be efficiently recognized using BFS search.

To establish Theorem~\ref{thm:pseudomain}, we in fact prove the
following quantitatively more precise result. It directly implies that
for any fixed digraph $F$ without a height function, there exists a
constant $C\ge 1$ such that every digraph $D$ of sufficiently large
minimum outdegree contains an $F$-free subdigraph $D'$ with
$\delta^+(D')\ge \delta^+(D)/C$. Thus we can avoid $F$ while retaining
a constant fraction of the minimum outdegree.

\begin{theorem}\label{thm:main}
Let $k,m$ be positive integers. Then there exists $d=O_m(k)$ such that every
digraph of minimum out-degree at least $d$ contains a subdigraph $H$ of
minimum out-degree at least $k$ such that every subdigraph of $H$ on at most
$m$ vertices admits a height function.
\end{theorem}

We now prepare for the proof of Theorem~\ref{thm:main}. Set $q=m+1$.
All colorings below are colorings of the vertices with colors from
$\mathbb Z/q\mathbb Z$. We say that an edge $u\to v$ is
\emph{compatible with a coloring} $\phi$ if $\phi(v)=\phi(u)+1$, and
we say that $\phi$ is \emph{compatible with a digraph} $F$ if every
edge of $F$ is compatible with $\phi$.

The idea of the proof is to find a subdigraph $H$ of large minimum
out-degree such that every subdigraph of $H$ on at most $m$ vertices is
contained in a blow-up of a directed path, and hence admits a height
function. In fact, we will show that every such subdigraph is contained
in a blow-up of the directed cycle $C_q$. Since it has at most $m$
vertices, one of the $q=m+1$ classes of the blow-up is empty, and
deleting this class turns the cycle into a directed path.

To achieve this, we will construct a partition
$V(H)=X_0\cup\cdots\cup X_{q-1}$ and colorings
$\phi_0,\ldots,\phi_{q-1}:V(H)\to\mathbb Z/q\mathbb Z$ such that
$\phi_i$ is compatible with $H-X_i$ for every $i$. Then every subdigraph
of $H$ on at most $m$ vertices avoids some $X_i$, and is therefore
compatible with $\phi_i$. Since every digraph which has a compatible
coloring is a subdigraph of a blow-up of the directed cycle $C_q$, this
will complete the proof.

The following two lemmas are the main ingredients to the proof of
Theorem~\ref{thm:main}. The first lemma will provide the partition
$X_0,\ldots,X_{q-1}$. More precisely, we assign integer levels to the
vertices and let the $X_i$ be the level classes modulo $q$. The
important properties of these levels are that an edge cannot decrease
the level by more than one, and that the subdigraph induced by any
bounded number of consecutive levels has bounded maximum in-degree.

The second lemma is a tool to construct a suitable coloring. It shows that on a set of
vertices with large out-degree but bounded in-degree, a coloring which
has already been defined outside the set can be extended so that every
vertex has many compatible outgoing edges. Applying this successively to
blocks of consecutive levels will allow us to construct the colorings
$\phi_i$ while retaining sufficiently many outgoing edges at every step.

\begin{lemma}\label{lem: levels}
Let $D$ be a strongly connected digraph in which every vertex has
out-degree $d\ge 2$. Then there exists a function
$\ell:V(D)\to\mathbb Z$ such that the following hold.
\begin{enumerate}
    \item If $u\to v$, then $\ell(v)\ge \ell(u)-1$.
    \item If $W\subseteq V(D)$ satisfies
    $\ell(W)\subseteq\{t,t+1,\ldots,t+s\}$ for some $t\in \mathbb{Z}, s\ge 0$, then
    $\Delta^-(D[W])\le d^{s+2}$.
\end{enumerate}
\end{lemma}

\begin{proof}
Consider the simple random walk on $D$, which from every vertex chooses
one of its $d$ outgoing edges uniformly at random. Since $D$ is finite
and strongly connected, this Markov chain has a positive stationary
distribution~\cite[Proposition~1.14]{LevinPeres2017}. Let $w(v)>0$ denote the stationary weight/probability of a vertex $v$. By the definition of a stationary
distribution, we get
\[
w(v)=\sum_{u\to v}\frac{w(u)}d,
\]
and hence $dw(v)=\sum_{u\to v}w(u)$. For every $v\in V(D)$, we now define
$\ell(v)=\lfloor\log_d w(v)\rfloor \in \mathbb{Z}$ and claim that it satisfies the desired properties in the lemma.

So consider any edge $u\to v$ in $D$. Since $w(u)$ is one of the terms in the above sum,
$w(u)\le dw(v)$. Therefore $\log_d w(u)\le\log_d w(v)+1$, which
implies $\ell(v)\ge\ell(u)-1$, as desired.

For the second claim, suppose $\ell(W)\subseteq\{t,t+1,\ldots,t+s\}$.
Then every $u\in W$ satisfies $w(u)\ge d^t$, while every $v\in W$
satisfies $w(v)<d^{t+s+1}$. Thus, for every $v\in W$,
$\sum_{\substack{u\in W\\u\to v}}w(u)$ is at least
$d^-_{D[W]}(v)d^t$, while $dw(v)$ is less than $d^{t+s+2}$.
Therefore $\Delta^-(D[W])\le d^{s+2}$.
\end{proof}

As mentioned earlier, the next lemma allows us to extend a partial coloring to an additional set of vertices as long as the maximum in-degree of the subdigraph induced by them is small enough. The idea is that the upper bound on the in-degree restricts the dependencies of a random coloring so that we can utilize the Lov\'asz Local Lemma. To apply the Lov\'asz Local Lemma, a specific inequality between the original degree $r$, the upper bound $B$ on the in-degree and the number of colors $q$ needs to be satisfied. It is simple to see that this inequality is satisfied when $q$ and $B$ are both at most polynomially large in $r$, which will be the case in the proof of Theorem~\ref{thm:main} as long as $k$ is large enough compared to $m$.
\begin{lemma}\label{lem: coloring}
Let $q,r,B$ satisfy $4(2qr+1)(B+1)e^{-r/4}<1$. Let $J$ be a digraph on the
disjoint union $W\cup Y$ such that every vertex in $W$ has at least $3qr$
out-neighbors in $J$ and $\Delta^-(J[W])\le B$. Then every coloring of $Y$ by elements of $\mathbb{Z}/q\mathbb{Z}$
can be extended to a coloring of $W\cup Y$ such that every vertex in $W$
has at least $r$ compatible outgoing edges.
\end{lemma}

\begin{proof}
Start with an arbitrary coloring of $Y$. As long as there is an uncolored
vertex $v\in W$ with at least $qr$ colored out-neighbors, let us choose such a
vertex. Some color appears on at least $r$ of these out-neighbors, so give
$v$ the preceding color. Thus $v$ has at least $r$ compatible outgoing
edges.

Let $U\subseteq W$ be the set of vertices which remain uncolored when this
procedure stops. Every $v\in U$ has fewer than $qr$ colored out-neighbors
and, since $v$ has at least $3qr$ out-neighbors in $J$, at least $2qr$
out-neighbors in $U$. For each $v\in U$, choose a set
$S_v\subseteq N^+(v)\cap U$ of size $2qr$.

Now color the vertices of $U$ independently and uniformly from
$\mathbb Z/q\mathbb Z$. For $v\in U$, let $\mathcal A_v$ be the event that
fewer than $r$ vertices of $S_v$ have color one more than $v$. Conditional
on the color of $v$, this number has distribution
$\operatorname{Bin}(2qr,1/q)$, and hence has mean $2r$. A standard Chernoff
bound~\cite{Chernoff1952} gives $\Pr(\mathcal A_v)<e^{-r/4}$.

The event $\mathcal A_v$ depends only on the colors of the $2qr+1$ vertices
in $\{v\}\cup S_v$. Each color variable occurs in its own event and in
events corresponding to its in-neighbors. Since the maximum in-degree of
$J[U]$ is at most $B$, each $\mathcal A_v$ is dependent on fewer than
$(2qr+1)(B+1)$ other events. By the Lov\'asz Local
Lemma~\cite{ErdosLovasz1975} and our assumption
$4(2qr+1)(B+1)e^{-r/4}<1$, there is a coloring for which none of the events
$\mathcal A_v$ occurs. Clearly, this coloring then extends the initial given coloring of $Y$ while having the desired property, and this concludes the proof.
\end{proof}
Now, we are ready to prove Theorem~\ref{thm:main}.
\begin{proof}[Proof of Theorem~\ref{thm:main}]
Set $q=m+1$, $K=\max\{k,Cq^3\}$, and $d=(3q)^qK$, where $C$ is a
sufficiently large absolute integer. Let $D$ be a digraph with minimum
out-degree at least $d$. We will construct a subdigraph $H$ of $D$ of
minimum out-degree at least $K$, a partition
$V(H)=X_0\cup\cdots\cup X_{q-1}$, and colorings
$\phi_0,\ldots,\phi_{q-1}$ such that $\phi_i$ is compatible with
$H-X_i$ for every $i$. Since every set of at most $m$ vertices avoids
some $X_i$, the subdigraph it induces is compatible with $\phi_i$. It is
therefore contained in a blow-up of the directed cycle $C_q$, and hence
in a blow-up of a directed path, so it admits a height function.

Starting with the original digraph, retain exactly $d$ outgoing edges at
every vertex and pass to a sink strongly connected component. Since no arcs leave such a component, every vertex in the subdigraph induced by it retains the same out-degree as in the full digraph. We may
therefore assume without loss of generality from now on that $D$ is strongly connected and every
vertex has out-degree $d$.

Let $\ell$ be the level function given by Lemma~\ref{lem: levels} and define
\[
X_i=\{v\in V(D):\ell(v)\equiv i\pmod q\},
\qquad i=0,\ldots,q-1.
\]

We will use the following claim repeatedly.

\begin{claim}
Let $i\in\{0,\ldots,q-1\}$ and $r\ge K$, and let $F\subseteq D$ be a
spanning subdigraph in which every vertex has out-degree $3qr$. Then $F$
contains a spanning subdigraph $F'$ in which every vertex has out-degree
$r$, together with a coloring $\phi:V(D)\to\mathbb Z/q\mathbb Z$ which is
compatible with $F'-X_i$.
\end{claim}

\begin{proof}
For $j\in\mathbb Z$, let
$W_j=\{v:i+jq<\ell(v)<i+(j+1)q\}$. Our strategy will be to color every vertex of $X_i$ with color
$0$, and then extend this coloring to the sets $W_j$ in decreasing
order of $j$. Note that there is some $j_0$ such that $W_j$ is empty for all $j\ge j_0$, and hence we may start by coloring $W_{j_0}$ first and then decreasing $j$ successively.

Suppose that we have already colored all $W_{j'}$ with $j'>j$ so that every
vertex in these sets has at least $r$ compatible outgoing edges, and let
$Y$ be the set of vertices which have already been colored. Every
out-neighbor in $F$ of a vertex in $W_j$ lies in $W_j\cup Y$. Indeed, by
Lemma~\ref{lem: levels} an edge can decrease the level by at most one, and
the level immediately below $W_j$ belongs to $X_i$, while all higher
levels have already been colored. Moreover, $W_j$ consists of $q-1$
consecutive levels, so Lemma~\ref{lem: levels} gives
$\Delta^-(F[W_j])\le d^q$.

We may therefore apply Lemma~\ref{lem: coloring} to $J=F[W_j\cup Y]$,
with $W=W_j$ and $B=d^q$, and extend the coloring to $W_j$ so that every
vertex in $W_j$ has at least $r$ compatible outgoing edges. Note that the
numerical condition in Lemma~\ref{lem: coloring} is satisfied by the
choice of $C$, since $r\ge K\ge Cq^3$ and $B=d^q$. Repeating this for
all $j$ gives a coloring $\phi$ of $V(D)$ such that every vertex outside
$X_i$ has at least $r$ compatible outgoing edges in $F$.

For every vertex outside $X_i$, retain exactly $r$ compatible outgoing
edges, and for every vertex in $X_i$, retain any $r$ outgoing edges. The
resulting spanning subdigraph $F'$ has out-degree $r$ at every vertex, and
$\phi$ is compatible with $F'-X_i$.
\end{proof}

Set $F_0=D$. Starting from $F_0$, apply the claim successively for
$i=0,\ldots,q-1$. At step $i$, apply it with
$r=(3q)^{q-i-1}K$. This gives a spanning subdigraph
$F_{i+1}\subseteq F_i$ in which every vertex has out-degree
$(3q)^{q-i-1}K$, together with a coloring $\phi_i$ compatible with
$F_{i+1}-X_i$. Since subsequent steps only delete edges, $\phi_i$ remains
compatible with $F_q-X_i$.

Thus, setting $H=F_q$, every vertex of $H$ has out-degree $K\ge k$, and for
every $i\in\{0,\ldots,q-1\}$ there is a coloring $\phi_i$ compatible with
$H-X_i$. By the observation at the beginning of the proof, every
subdigraph of $H$ on at most $m$ vertices admits a height function.
\end{proof}

\paragraph*{AI Disclosure.} The proof idea was discovered by an LLM. We significantly restructured and rewrote an initial draft produced by the same LLM, yielding the proof presented here. We take responsibility for mathematical correctness and exposition. The high-level direction of the research process (asking the directing questions, evaluating and digesting the model responses, putting the results into context, e.g. in the introduction) is due to the authors. We used an LLM to help assemble the bibliography.

\bibliographystyle{plainnat}
\bibliography{references}

\end{document}